\documentclass[11pt]{article}
\usepackage[margin=1in]{geometry}
\usepackage{amsmath,amssymb,amsthm}
\usepackage{booktabs}
\usepackage{microtype}
\usepackage[hidelinks]{hyperref}
\usepackage{tikz}
\usetikzlibrary{decorations.pathreplacing}

\theoremstyle{plain}
\newtheorem{theorem}{Theorem}
\newtheorem{lemma}[theorem]{Lemma}
\newtheorem{corollary}[theorem]{Corollary}

\theoremstyle{definition}
\newtheorem{definition}{Definition}
\newtheorem{remark}{Remark}
\newtheorem{example}{Example}

\newcommand{\rot}{\operatorname{rot}}
\newcommand{\pref}{\operatorname{pref}}
\newcommand{\VT}{\operatorname{VT}}
\newcommand{\I}{\mathrm{I}}
\newcommand{\D}{\mathrm{D}}
\newcommand{\bigO}{\mathcal{O}}

\title{Covering Sequences for Insertions or Deletions}
\author{%
  Huy Pham\textsuperscript{1}, Hoang Ta\textsuperscript{1}, and Van Khu Vu\textsuperscript{2}\\[0.4em]
  {\small \textsuperscript{1}Hanoi University of Science and Technology, Vietnam}\\
  {\small \textsuperscript{2}VinUniversity, Vietnam}%
}
\date{}

\begin{document}
\maketitle

\begin{abstract}
Motivated by applications such as the testing of event detectors, we study the minimum length of a covering sequence for insertions or deletions. Over an alphabet of size $q$, such a sequence is a cyclic word whose length-$n$ windows form a covering code of radius $R$. Specifically, for insertions, every word of length $n+R$ must contain some window as a subsequence, whereas for deletions, every word of length $n-R$ must be a subsequence of some window. We first show that, for every fixed $q$ and $R$, this minimum length has order $q^n/n^R$ for both insertions and deletions, which is also the order of the minimum size of an ordinary covering code. To prove the upper bound, we give a transfer construction that combines an ordinary covering code with an unavoidable set. From an algorithmic point of view, we use Varshamov--Tenengolts-type syndromes to construct two explicit deletion covering sequences of order-optimal length. For both sequences, we also give algorithms that find a window covering any given word, and read the window at any given address, in time polynomial in $n$ and $q$.
\end{abstract}


\section{Introduction}\label{sec:intro}

Let $\Sigma=\{0,\ldots,q-1\}$ with $q\ge2$. A \emph{covering code} of radius $R$ is a set $C\subseteq\Sigma^n$ of codewords such that every word of $\Sigma^n$ is within distance $R$ of some codeword. Covering codes are classical objects in coding theory and combinatorics, with applications such as lossy data compression, where each source word is represented by a nearby codeword, and football pools~\cite{cohen1997}. Covering sequences give a compact representation of such codes. A \emph{Hamming covering sequence} of order $n$ and radius $R$ is a cyclic word $S$ over $\Sigma$ such that every word in $\Sigma^n$ differs from some length-$n$ window of $S$ in at most $R$ positions. In other words, the length-$n$ windows of $S$, one starting at each of its positions, form a Hamming covering code of radius $R$. For $R=0$, every word of length $n$ must occur as a window, and de Bruijn sequences~\cite{debruijn1946} attain the minimum length $q^n$. For $R\ge1$, each window covers many words, so much shorter sequences exist.

The minimum length of Hamming covering sequences is now known up to a constant factor. These sequences were introduced in~\cite{chung2004}, where a probabilistic construction gave an upper bound within a factor $\bigO(\log n)$ of the sphere-covering bound, and this result was extended to all alphabet sizes in~\cite{vu2005}. The same approach was later applied to covering sequences for more general systems of balls~\cite{chungcooper2005}. Explicit constructions were then given in~\cite{chee2024,chee2025}. More recently, an explicit construction in~\cite{tavu2026} removed the logarithmic factor and attained the sphere-covering bound up to a constant factor for every fixed $q$ and $R$. Related cyclic structures appear in~\cite{etzion2026}.

Beyond the Hamming distance, covering codes have also been studied for the insertion--deletion distance. One motivation comes from MapReduce algorithms for similarity joins under the edit distance, in which such codes are used as anchor points~\cite{afrati2012,afrati2014}. Since a word of length $n+R$ (resp.\ $n-R$) is within insertion--deletion distance $R$ of a word of length $n$ exactly when it is obtained from that word by $R$ insertions (resp.\ deletions), two kinds of covering codes arise. An \emph{insertion} (resp.\ \emph{deletion}) \emph{covering code} of radius $R$ is a set $C\subseteq\Sigma^n$ such that every word of length $n+R$ (resp.\ $n-R$) can be obtained from some codeword by $R$ insertions (resp.\ deletions). For every fixed $q$ and $R$, the sphere-covering bounds and the constructions of~\cite{lenz2021} show that the minimum size of such a code has order $q^n/n^R$ in both cases; for example, the binary Varshamov--Tenengolts codes~\cite{vt1965} are perfect single-deletion codes~\cite{levenshtein1992}, and hence also single-deletion covering codes. These bounds were later improved for single insertions~\cite{pikhurko2025}, and for every fixed insertion radius and for deletions over large alphabets~\cite{xie2026}.

In this work, we study covering sequences for insertions and for deletions. We call a cyclic word $S$ an \emph{insertion covering sequence} of order $n$ and radius $R$ if every word of length $n+R$ contains some length-$n$ window of $S$ as a subsequence, and a \emph{deletion covering sequence} of order $n$ and radius $R$ if every word of length $n-R$ is a subsequence of some length-$n$ window of $S$. Equivalently, the windows of $S$ form an insertion or a deletion covering code, respectively. Let $M_\I(n,R)$ and $M_\D(n,R)$ be the minimum lengths of such sequences. To the best of our knowledge, these sequences have not been studied before. They are harder to construct than Hamming covering sequences, because the size of a deletion ball depends on its center, and because cutting a target at one position may require cutting its center at another position. Hence the linear constructions used for the Hamming distance do not apply directly.


The minimum lengths $M_\I(n,R)$ and $M_\D(n,R)$ are also of interest in applications. First, in pattern-matching schemes for lossy data compression, the encoder describes a source word by the starting position of an approximate match in a string shared with the decoder~\cite{dembo2002}. These schemes measure closeness by a per-letter distortion, but the same idea applies to other distances: a covering sequence can play the role of the shared string, since every source word then has a match within the chosen distance, and a shorter sequence gives shorter addresses. Second, deletion covering sequences describe test inputs for detectors of ordered events, such as the serial episodes studied in the analysis of telecommunication alarms~\cite{mannila1997}. Suppose that events arrive one per time unit and that a detector recognizes a pattern of $n-R$ events whenever these events occur in order among $n$ consecutive arrivals. Then a periodic input triggers every pattern exactly when its period is a deletion covering sequence of order $n$ and radius $R$, and a shorter period gives a shorter test. In the terminology of~\cite{kosche2022}, this means that the periodic word is universal for subsequences of length $n-R$ in bounded ranges of length $n$.

\paragraph{Contributions.} This paper makes two contributions. The first contribution determines the order of $M_\I(n,R)$ and $M_\D(n,R)$. Namely,

\begin{theorem}\label{thm:order}
For every fixed $q\ge2$ and $R\ge1$ and each $\star\in\{\I,\D\}$, we have $M_\star(n,R)=\Theta_{q,R}(q^n/n^R)$ as $n\to\infty$.
\end{theorem}

The lower bound follows from the sphere-covering bounds, since the windows of a covering sequence form an ordinary covering code. The upper bound comes from a transfer construction (Theorem~\ref{thm:transfer}), which combines an ordinary covering code of length $n-m$ with an unavoidable set of words of length $m$. Optimizing the choice of $m$, we obtain a factor of at
most $2(R+1)(1+1/R)^R$ between the normalized asymptotic
constants for covering sequences and ordinary covering
codes (Corollary~\ref{cor:constant}). Hence placing all codewords on one cycle costs only a constant factor.

Our second contribution makes the transfer construction explicit for deletions. Combining Varshamov--Tenengolts-type codes with two prefix sets, namely the unavoidable set of~\cite{chp2004} and the set of prenecklaces~\cite{ruskey1992}, we obtain two deletion covering sequences of lengths at most $\bigl(2(R+1)^{R+1}/\lfloor q/2\rfloor^R+o(1)\bigr)q^n/n^R$ and $q/(q-1)$ times this bound, respectively. For both sequences and fixed $R$, we give algorithms that run in time polynomial in $n$ and $q$ without generating the sequence: the first finds the address of a window that covers a given word, and the second reads the window at a given address.

\section{Preliminaries and notation}\label{sec:preliminaries}

Let $\Sigma=\{0,1,\dots,q-1\}$ be ordered by
$0<1<\cdots<q-1$. Write $\Sigma^k$ for the set of words of
length $k$, $|w|$ for the length of a word $w$, and $uv$ for
the concatenation of $u$ and $v$. For words $u$ and $v$, we write
$u<v$ in \emph{lexicographic order} if $u$ is a proper prefix
of $v$ or if, at the first position where they differ, the
symbol of $u$ is smaller than the corresponding symbol of $v$.

A \emph{factor} is a consecutive block of symbols. We write
$u\preceq v$ if $u$ is a \emph{subsequence} of $v$, obtained
by retaining symbols of $v$ in their original order.

For a finite or infinite word $w$ with at least $j$ symbols,
let $\pref_j(w)$ denote its first $j$ symbols. For a finite word
$w$ and $0\leq j\leq |w|$, the left rotation $\rot_j(w)$ moves
the first $j$ symbols of $w$ to the end in the same order.
Thus, if $w=uv$ with $|u|=j$, then $\rot_j(w)=vu$.
In particular, $\rot_0(w)=\rot_{|w|}(w)=w$.
For $k\geq 1$, write $w^k$ for the concatenation of $k$ copies
of $w$, and for nonempty $w$ write $w^\infty$ for its infinite
repetition.

For a word $x\in\Sigma^k$ with $k>R$, define its radius-$R$
\emph{insertion ball} and \emph{deletion ball} by
\[
I_R(x)=\{y\in\Sigma^{k+R}:x\preceq y\},
\qquad
D_R(x)=\{y\in\Sigma^{k-R}:y\preceq x\}.
\]

We say that the center $x$ \emph{covers} a target $y$ if
$y\in I_R(x)$ in the insertion model or $y\in D_R(x)$ in the
deletion model. We index the two models by $\star\in\{\I,\D\}$.
In expressions of the form $k\pm R$, the sign is $+$ for
insertions and $-$ for deletions.

A set $C\subseteq\Sigma^k$ is a radius-$R$ \emph{$\star$-covering code}
if every target in $\Sigma^{k\pm R}$ is covered by some $x\in C$.
Let $K_\star(k,R)$ denote the minimum size of such a code.
Equivalently, a cyclic word is a $\star$-covering sequence of
order $n$ if its length-$n$ windows form a $\star$-covering code.
We suppress the dependence of $K_\star$ and $M_\star$ on $q$.

Unless otherwise stated, all asymptotic statements are
taken as $n\to\infty$, with $q$ and $R$ fixed.
For positive sequences $(a_n)$ and $(b_n)$, we write
$a_n\sim b_n$ if $a_n/b_n\to 1$, or equivalently,
$a_n=(1+o(1))b_n$. More generally, for a fixed
constant $c>0$, we have
\[
 \frac{a_n}{b_n}\to c
 \quad\Longleftrightarrow\quad
 a_n=(c+o(1))b_n
 \quad\Longleftrightarrow\quad
 a_n\sim cb_n.
\]
\section{The transfer construction}\label{sec:transfer}
In this section, we will show how to construct a covering sequence of order $n$ from a covering
code with codewords of length $n-m$. Given a target, we first
rotate it so that its length-$m$ prefix belongs to a fixed set.
We then choose a codeword that covers the remaining suffix and
prepend the same prefix. The resulting length-$n$ center will cover
the rotated target.

\begin{lemma}\label{lem:cuts}
Let $a\preceq b$. (i) For every $t$ there is a $j$ with
$\rot_j(a)\preceq\rot_t(b)$. (ii) For every $j$ there is a $t$ with
$\rot_j(a)\preceq\rot_t(b)$.
\end{lemma}

\begin{proof}
Both parts follow by tracking a fixed embedding through a cut. Fix positions
$p_1<\cdots<p_{|a|}$ in $b$ that realize $a$, and call them marked. For (i),
let $j$ be the number of marked positions at most $t$. In $\rot_t(b)$ the
marked symbols are read in the order $a_{j+1},\ldots,a_{|a|},a_1,\ldots,a_j$,
because the marked positions on each side of the cut remain in increasing
order, so $\rot_j(a)\preceq\rot_t(b)$, including the cases $j=0$ and $j=|a|$.
For (ii), choose $t=p_j$ if $j>0$ and $t=0$ if $j=0$; exactly $j$ marked
positions are then at most $t$, and the argument for (i) applies.
\end{proof}

\begin{figure}[ht]
\centering
\begin{tikzpicture}[x=5mm, y=8mm, font=\small]
    \fill[gray!15] (0,0) rectangle (7,.7);
    \fill[gray!15] (5,-1.3) rectangle (12,-.6);

    \foreach \p [count=\i] in {2,4,5,7,9,11} {
        \pgfmathtruncatemacro{\newpos}{mod(\p-1-7+12,12)+1}
        \fill[blue!18] ({\p-1},0) rectangle (\p,.7);
        \fill[blue!18] ({\newpos-1},-1.3) rectangle (\newpos,-.6);
        \node[blue!65!black] at ({\p-.5},.35) {$a_{\i}$};
        \node[blue!65!black] at ({\newpos-.5},-.95) {$a_{\i}$};
    }

    \draw (0,0) rectangle (12,.7);
    \draw (0,-1.3) rectangle (12,-.6);
    \foreach \k in {1,...,11} {
        \draw[gray!60] (\k,0) -- (\k,.7);
        \draw[gray!60] (\k,-1.3) -- (\k,-.6);
    }

    \node[anchor=east] at (-.2,.35) {$b$};
    \node[anchor=east] at (-.2,-.95) {$\rot_t(b)$};
    \draw[red!75!black,thick] (7,-.12) -- (7,.85);
    \draw[<->,red!75!black] (0,1) --
        node[above] {$t=7$ positions} (7,1);
    \draw[red!75!black,thick] (5,-1.42) -- (5,-.48);
\end{tikzpicture}
\caption{The red cut leaves $j=4$ marked symbols on its left.
After rotation, the shaded piece moves to the end, and the blue
cells read $a_5a_6a_1a_2a_3a_4=\rot_4(a)$.}
\label{fig:rotation-cuts}
\end{figure}
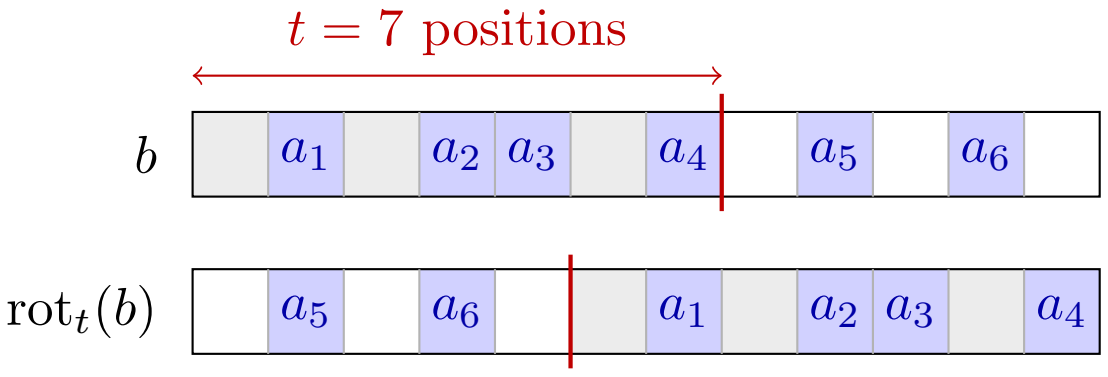

\begin{corollary}\label{cor:rotation}
In both edit models, if $x$ covers $y$, then every rotation of $y$ is covered
by some rotation of $x$.
\end{corollary}

\begin{proof}
The two models use the two parts of Lemma~\ref{lem:cuts}. In the insertion
model $x\preceq y$, and part~(i) with $a=x$ and $b=y$ applies to every rotation
of $y$. In the deletion model $y\preceq x$, and part~(ii) with $a=y$ and $b=x$
applies to every rotation of $y$.
\end{proof}

\begin{definition}[Prefix set]
A set $Q\subseteq\Sigma^m$ is a \emph{prefix set} if
\[
\forall L\geq m,\quad \forall y\in\Sigma^L,\quad
\exists j\in\{0,\ldots,L-1\}
\quad\text{such that}\quad
\operatorname{pref}_m(\operatorname{rot}_j(y))\in Q.
\]
Equivalently, every word of length at least $m$, read cyclically,
has a consecutive length-$m$ window belonging to $Q$.
\end{definition}

Two words $x,y\in\Sigma^m$ are \emph{rotation-equivalent} if
$y=\operatorname{rot}_j(x)$ for some $j\in\{0,\ldots,m-1\}$.
A \emph{necklace} is an equivalence class under this relation.
It consists of all the distinct rotations of any one of its
members. We write $N(m)$ for the number of necklaces over the
fixed alphabet $\Sigma$, where $q=|\Sigma|$. For example, over
the binary alphabet, the necklaces of length two are
\[
\{00\},\qquad \{01,10\},\qquad \{11\}.
\]

The following formula for the number of necklaces of length $m$ over an
alphabet of size $q$ is well known (see, e.g., \cite{gkp1994};
see also \cite[Lemma~6]{hofmeister2026}):
\[
 N(m)
 =\frac{1}{m}\sum_{j=0}^{m-1}q^{\gcd(m,j)}
 =\frac{1}{m}\sum_{d\mid m}\varphi(d)q^{m/d},
\]
where $\varphi$ is Euler's totient function.
In particular, for fixed $q\geq 2$,
\[
 N(m)=(1+o(1))\frac{q^m}{m}
 \qquad\text{as }m\to\infty.
\]

A set $U\subseteq\Sigma^m$ is \emph{unavoidable} if every
one-sided infinite word $y=y_1y_2\cdots$ over $\Sigma$ contains
at least one member of $U$ as a consecutive block. In other
words, there is some $i\geq 1$ such that
$y_i y_{i+1}\cdots y_{i+m-1}\in U$.

\begin{lemma}\label{lem:prefixset}
Every prefix set in $\Sigma^m$ has at least $N(m)$ elements. Every unavoidable
set in $\Sigma^m$ is a prefix set, and there is an unavoidable set with
exactly $N(m)$ elements.
\end{lemma}

\begin{proof}
The lower bound comes from words of length exactly $m$: the rotations of such
a word form its necklace, so a prefix set meets each of the $N(m)$ disjoint
necklaces. Next, let $U$ be unavoidable and let $y$ have length at least $m$.
Some factor of the infinite word $y^\infty=yyy\cdots$ belongs to $U$; if it
starts at position $j$, numbered from zero, then it consists of the first $m$
symbols of $\rot_{j\bmod|y|}(y)$, since $m\le|y|$. Hence $U$ is a prefix set.
Finally, an unavoidable set with $N(m)$ elements exists~\cite{mykkeltveit1972},
and an explicit construction is given in~\cite[Theorems 1 and 2]{chp2004}.
\end{proof}

Choosing one representative from each necklace does not give a prefix set in
general. For example, the least representatives of the four binary necklaces
of length three are $000$, $001$, $011$ and $111$, but every rotation of the
word $010101$ begins with $010$ or $101$.

\paragraph{Block of a word:} We shall place every rotation of each center inside one
block. For $x=x_1\cdots x_n$, the \emph{block} of $x$ is the word
$x_1\cdots x_n\,x_1\cdots x_{n-1}$ of length $2n-1$.


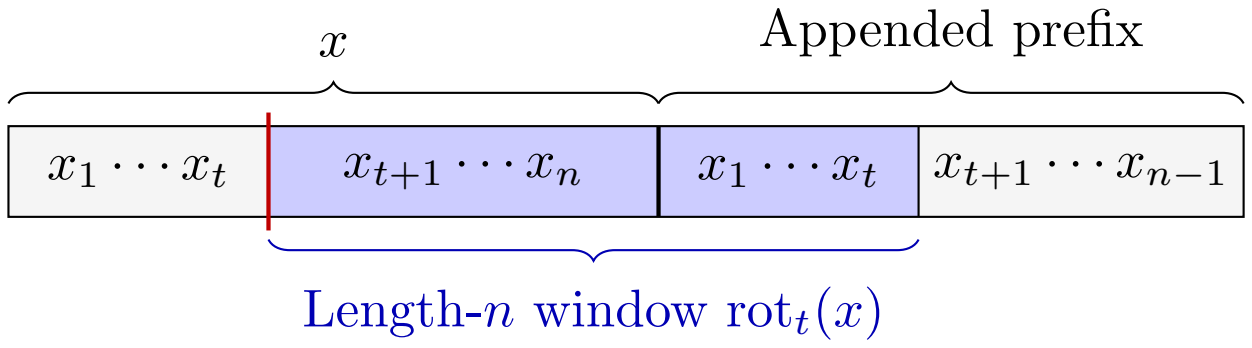
\begin{figure}[ht]
\centering
\begin{tikzpicture}[x=4.3mm, y=6mm, font=\small]
    \fill[gray!8] (0,0) rectangle (19,1);
    \fill[blue!20] (4,0) rectangle (14,1);
    \draw (0,0) rectangle (19,1);
    \draw[thick] (10,0) -- (10,1);
    \draw (14,0) -- (14,1);
    \draw[red!75!black,thick] (4,-.15) -- (4,1.15);

    \node at (2,.5)    {$x_1\cdots x_t$};
    \node at (7,.5)    {$x_{t+1}\cdots x_n$};
    \node at (12,.5)   {$x_1\cdots x_t$};
    \node at (16.5,.5) {$x_{t+1}\cdots x_{n-1}$};

    \draw[decorate,decoration={brace,amplitude=4pt}]
        (0,1.25) -- node[above=5pt] {$x$} (10,1.25);
    \draw[decorate,decoration={brace,amplitude=4pt}]
        (10,1.25) -- node[above=5pt] {Appended prefix} (19,1.25);

    \draw[blue!70!black,decorate,decoration={brace,mirror,amplitude=4pt}]
        (4,-.25) -- node[below=5pt] {Length-$n$ window $\rot_t(x)$}
        (14,-.25);
\end{tikzpicture}
\caption{The blue window starts after the first $t$ symbols of $x$
and ends after the first $t$ symbols of the appended prefix.}
\label{fig:block-window}
\end{figure}

For $0\le t<n$, the window
of length $n$ starting at position $t+1$ of the block is $\rot_t(x)$, so every
rotation of $x$ lies inside the block. This way of writing a rotation class
also occurs in constructions of Hamming covering
sequences~\cite{chung2004,chee2024}.

\begin{theorem}\label{thm:transfer}
Let $1\le m<n-R$, let $Q\subseteq\Sigma^m$ be a prefix set, and let
$C\subseteq\Sigma^{n-m}$ be a $\star$-covering code. Any cyclic concatenation
of the blocks of all words $uc$ with $(u,c)\in Q\times C$ is a $\star$-covering
sequence of order $n$ and length $(2n-1)|Q||C|$. In particular,
\begin{equation}\label{eq:transfer}
 M_\star(n,R)\le(2n-1)N(m)K_\star(n-m,R).
\end{equation}
\end{theorem}

\begin{proof}
For each $(u,c)\in Q\times C$, write $x=uc$ and form the block as shown in Figure \ref{fig:tail-block}. Concatenate these blocks in any order and read the resulting
sequence $S$ cyclically. The appended copy ensures that, for
$0\leq j<n$, the length-$n$ window starting at position $j+1$
of $B(u,c)$ is $\operatorname{rot}_j(uc)$.

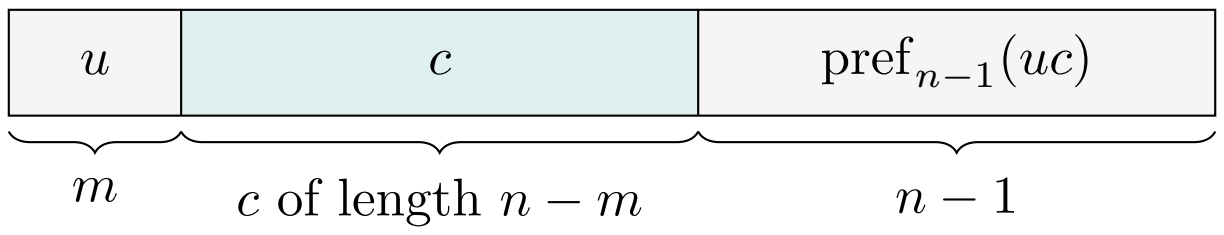
\begin{figure}[htbp]
\centering
\begin{tikzpicture}[x=5.7mm, y=7mm, font=\small]
    \fill[gray!8] (0,0) rectangle (2,1);
    \fill[teal!12] (2,0) rectangle (8,1);
    \fill[gray!8] (8,0) rectangle (14,1);

    \draw (0,0) rectangle (14,1);
    \draw (2,0) -- (2,1);
    \draw (8,0) -- (8,1);

    \node at (1,.5)     {$u$};
    \node at (5,.5)     {$c$};
    \node at (11,.5)    {$\operatorname{pref}_{n-1}(uc)$};

    \draw[decorate,decoration={brace,mirror,amplitude=4pt}]
        (0,-.15) -- node[below=5pt] {$m$} (2,-.15);
    \draw[decorate,decoration={brace,mirror,amplitude=4pt}]
        (2,-.15) -- node[below=5pt] {$c$ of length $n-m$} (8,-.15);
    \draw[decorate,decoration={brace,mirror,amplitude=4pt}]
        (8,-.15) -- node[below=5pt] {$n-1$} (14,-.15);
\end{tikzpicture}
\caption{The block $B(u,c)$ consists of the prefix $u$,
the tail $c$, and the first $n-1$ symbols of $uc$.
Its total length is $2n-1$.}
\label{fig:tail-block}
\end{figure}

Now let $y\in\Sigma^{n\pm R}$. Since $|y|\geq n-R>m$, the
prefix-set property gives a rotation $y'=uv$ of $y$ with $u\in Q$
and $v\in\Sigma^{(n-m)\pm R}$. Choose $c\in C$ that covers $v$.
Prepending $u$ to both words preserves the subsequence relation:
in the insertion case, $c\preceq v$ gives $uc\preceq uv$,
and in the deletion case, $v\preceq c$ gives $uv\preceq uc$.
Thus $uc$ covers $y'$. Since $y$ is a rotation of $y'$,
Corollary~\ref{cor:rotation} gives a rotation of $uc$ that covers
$y$. This rotation occurs entirely within $B(u,c)$, so $S$
contains a window covering $y$ regardless of the order of the
blocks. Therefore $S$ is a $\star$-covering sequence of order $n$.
There are $|Q||C|$ blocks of length $2n-1$. Choosing $Q$ of size
$N(m)$ by Lemma~\ref{lem:prefixset} and $C$ of minimum size
$K_\star(n-m,R)$ gives~\eqref{eq:transfer}.
\end{proof}

\begin{example}
A small binary case shows how both models undo different cuts within the same
block. Take $n=5$, $m=2$ and $R=1$. The set $U=\{00,01,11\}$ is unavoidable, since every occurrence of the symbol $0$ is followed
by either $0$ or $1$, while an infinite word
containing no $0$ necessarily contains $11$. For the
tails of length three we can take the insertion covering code
$\{000,011,100,111\}$ and the deletion covering code $\{010,011\}$, both of
the minimum size allowed by counting. Both codes contain $c=011$, and with
$u=01$ the block of $x=uc=01011$ is $010110101$, whose fifth window is
$\rot_4(x)=10101$. In the insertion model, take $y=101001$; its rotation
$y'=\rot_1(y)=01\,0011$ contains $x$ at the marked positions $1,2,3,5,6$, and
$y=\rot_5(y')$. Four marked positions are at most $5$, so Lemma~\ref{lem:cuts}
gives $\rot_4(x)\preceq y$. In the deletion model, take $y=1011$; its rotation
$y'=\rot_1(y)=01\,11$ is realized in $x$ at the marked positions $1,2,4,5$,
and $y=\rot_3(y')$. The third marked position is $4$, so
$y\preceq\rot_4(x)$. The two target cuts differ, yet both select the fifth
window of the same block.
\end{example}

\section{Proof of Theorem~\ref{thm:order} and the cost of the transfer}
\label{sec:bounds}

For $x\in\Sigma^n$, the insertion-ball size is independent of $x$, whereas the
deletion-ball size can depend on $x$. The standard size formula
and bound are~\cite{levenshtein1966,lenz2021}
\begin{gather}
 |I_R(x)|=V_\I(n,R)
=\sum_{j=0}^R\binom{n+R}{j}(q-1)^j = (1+o(1)) \cdot \dfrac{(q-1)^Rn^R}{R!},
\label{eq:insertion_ball}
\\
 |D_R(x)|\leq\binom{n}{R} = (1 + o(1)) \cdot \dfrac{n^R}{R!}
 \label{eq:deletion_ball}
\end{gather}
Since a cyclic sequence $S$ has $|S|$ window positions, its
windows must cover all $q^{n+R}$ insertion targets or all
$q^{n-R}$ deletion targets, respectively. Hence
\begin{equation}\label{eq:lower}
 M_\I(n,R)\geq\frac{q^{n+R}}{V_\I(n,R)},
 \qquad
 M_\D(n,R)\geq\frac{q^{n-R}}{\binom{n}{R}}.
\end{equation}

A weighted counting argument~\cite[Theorem 3]{lenz2021} sharpens the deletion
bound for ordinary codes, and hence for sequences.

Ordinary covering codes of radius $R$ can be assembled from codes of radius
one, as the following lemma shows.

\begin{lemma}\label{lem:product}
Let $s_1,\ldots,s_R\ge2$, and let $C_i\subseteq\Sigma^{s_i}$ be a
$\star$-covering code of radius one for each $i$. Then the set $C$ of
concatenations $c_1\cdots c_R$ with $c_i\in C_i$ is a $\star$-covering code of
radius $R$. In particular,
$K_\star(s_1+\cdots+s_R,R)\le\prod_{i=1}^RK_\star(s_i,1)$.
\end{lemma}

\begin{proof}
A target splits into pieces that the factors cover separately. Split a word
of length $s_1+\cdots+s_R\pm R$ into consecutive pieces $v_i$ of lengths
$s_i\pm1$, and choose $c_i\in C_i$ that covers $v_i$. In the insertion model,
concatenating the embeddings gives $c_1\cdots c_R\preceq v_1\cdots v_R$; in the
deletion model, deleting one symbol from each $c_i$ produces
$v_1\cdots v_R$.
\end{proof}

Radius-one codes of the required order are available in both the insertion and deletion models. For the former, $K_\I(s,1) = \bigO_q(q^s/s)$ by~\cite[Theorem 6]{lenz2021}, and for the latter, $K_\D(s,1)\le q^s/s$ by \eqref{eq:vt} below. Choosing
$s_i\in\{\lfloor k/R\rfloor,\lceil k/R\rceil\}$ with sum $k$, Lemma~\ref{lem:product} gives
\begin{align*}
    K_\star(k,R) \leq \bigO_{q,R} \left(\prod_{i=1}^{R}\dfrac{q^{s_i}}{s_i}\right)
\end{align*}

Observe that the product of
the $s_i$ is $(1+o(1))(k/R)^R$ and the product of the $q^{s_i}$ is $q^k$. This yields
 $K_\star(k,R)=\bigO_{q,R}(q^k/k^R)$ for both
$\star\in\{\I,\D\}$. The dependence of these codes on $R$ is studied in
greater detail in~\cite[Theorems 9 and 14]{lenz2021}.

\begin{proof}[Proof of Theorem~\ref{thm:order}]
Both bounds follow from the estimates above. For fixed $q$ and $R$, we have $V_\I(n,R) \sim (q-1)^Rn^R/R!$ and $|D_R(x)| \leq \binom nR\sim n^R/R!$ as $n \to \infty$ from \eqref{eq:insertion_ball} and \eqref{eq:deletion_ball}. Consequently, both lower bounds
in~\eqref{eq:lower} have order $q^n/n^R$. 

For the upper bound, take
$m=\lfloor n/2\rfloor$ and $k=n-m$, so that $m<n-R$ for large $n$. Note that
$N(m) = \bigO\left(q^m/m\right)$ and $K_\star(k,R)=\bigO(q^k/k^R)$. Theorem \ref{thm:transfer} gives
\begin{align*}
    M_\star(n,R) \leq \bigO \left(\dfrac{2n-1}{m} \cdot q^m \cdot \dfrac{q^k}{k^R}\right) = \bigO \left(\dfrac{2n-1}{m} \cdot \dfrac{q^n}{k^R}\right)
\end{align*}

We can see that $\dfrac{2n-1}{m} = \dfrac{2n-1}{\lfloor n/2 \rfloor} \to 4$ and $k^R = (n - \lfloor n/2\rfloor)^R \sim (n/2)^R$ as $n \to \infty$. As a result, $M_\star(n,R) \leq \bigO_{q,R}(q^n/n^R)$. Combining with the lower bound, we can obtain $M_{\star} = \Theta_{q,R}(q^n/n^R)$.
\end{proof}

A better choice of $m$ controls the leading constant. For each $\star$, we
define the normalized constants
$A_\star=\displaystyle\limsup_{k\to\infty} \dfrac{k^RK_\star(k,R)}{q^k}$ and
$B_\star=\displaystyle\limsup_{n\to\infty} \dfrac{n^RM_\star(n,R)}{q^n}$. Both are finite by the
estimates above, and $A_\star\le B_\star$ because the windows of a covering
sequence form an ordinary covering code.

\begin{corollary}\label{cor:constant}
For every fixed $q\ge2$ and $R\ge1$ and each
$\star\in\{\I,\D\}$, we have
\[
 A_\star\le B_\star
 \le 2(R+1)\left(1+\frac1R\right)^R A_\star.
\]
\end{corollary}

\begin{proof}
The first inequality follows from
$K_\star(n,R)\le M_\star(n,R)$. For the upper bound, fix $0<\alpha<1$ and set
$m=\lfloor\alpha n\rfloor$ and $k=n-m$.
By~\eqref{eq:transfer},
\[
 \frac{n^RM_\star(n,R)}{q^n}
 \le
 \frac{2n-1}{m}
 \frac{mN(m)}{q^m}
 \left(\frac{n}{k}\right)^R
 \frac{k^RK_\star(k,R)}{q^k}.
\]
Since $m/n\to\alpha$, $k/n\to1-\alpha$, and
$mN(m)/q^m\to1$, taking upper limits gives
\[
 B_\star\le
 \frac{2}{\alpha(1-\alpha)^R}A_\star.
\]

The function $\alpha(1-\alpha)^R$ attains its
maximum over $(0,1)$ at $\alpha=1/(R+1)$.
Substituting this value yields the claimed bound.
\end{proof}
\begin{remark}\label{rem:hamming}
The proof of Theorem~\ref{thm:transfer} uses only two properties of the
covering relation: if $c$ covers $v$, then $uc$ covers $uv$; and the rotation
property of Corollary~\ref{cor:rotation}. Both properties hold for Hamming
distance at most $R$, where rotating $x$ by the same amount as the target
suffices, so~\eqref{eq:transfer} and Corollary~\ref{cor:constant} also hold
for Hamming covering sequences. Ordinary Hamming covering codes within a
constant factor of the sphere-covering bound exist for fixed
$R$~\cite{ksv2003,chee2024}, so this argument recovers the order $q^n/n^R$ of
Hamming covering sequences established in~\cite{tavu2026}, where the
construction is explicit.
\end{remark}

\section{Explicit deletion sequences}\label{sec:explicit}
In this section, we give two explicit constructions of deletion covering
sequences of order $n$ and radius $R$ from Varshamov-Tenengolts-type
codes. In addition, we give polynomial-time addressing algorithms for
both constructions.

\subsection{Varshamov--Tenengolts code}
The binary Varshamov--Tenengolts (VT) codes were introduced to
correct single asymmetric errors~\cite{vt1965}. Levenshtein showed
that they also correct a single deletion or insertion
\cite{levenshtein1966}. Each binary VT class is perfect for one
deletion, so every binary word of length $s-1$ can be obtained
by deleting one symbol from exactly one codeword of length $s$
in the class~\cite{levenshtein1992}.

For a general alphabet $\Sigma=\{0,\ldots,q-1\}$, we use the version of Lenz et al.~\cite[Definition~4]{lenz2021}.
Let $\pi(\sigma)=\sigma\bmod 2$ for $\sigma\in\Sigma$. For
$0\le a\le s$ and $0\le b<\lfloor q/2\rfloor$, the non-binary extension of the Varshamov-Tenengolts code is defined as
\[
\VT_{a,b}(s)=\Bigl\{x\in\Sigma^s:
  \sum_{j=1}^{s}j\,\pi(x_j)\equiv a\pmod{s+1},\quad
  \sum_{j=1}^{s}\lfloor x_j/2\rfloor
    \equiv b\pmod{\lfloor q/2\rfloor}
\Bigr\}.
\]

The first congruence imposes the binary VT syndrome on the parity
word. For $q=2$, the second congruence is automatic, and the
definition recovers the classical binary VT classes.
Lenz et al.~\cite[Theorem~5]{lenz2021} show that every class
$\VT_{a,b}(s)$ is a single-deletion covering code for all $q\ge 2$ and 
\begin{align}
    K_D(s,1)\leq \frac{q^s}{(s+1)\lfloor q/2\rfloor} \leq \dfrac{q^s}{s}
    \label{eq:vt}
\end{align}

Given a target $v=v_1\cdots v_{s-1}\in\Sigma^{s-1}$, we will now show how
to insert one symbol into $v$ to obtain a codeword in $\VT_{a,b}(s)$. Set $z_i=v_i\bmod 2$ and
compute the weighted checksum $A=\sum_{i=1}^{s-1} i z_i$.
Scan the insertion positions $j=1,\ldots,s$, maintaining the
suffix sum $T_j=\sum_{i=j}^{s-1}z_i$, with $T_s=0$.
Inserting a bit $p\in\{0,1\}$ at position $j$ shifts
$z_j,\ldots,z_{s-1}$ one place to the right, so the new weighted
checksum is $A+T_j+jp$. At each position, test both values of $p$
and stop when
\[
A+T_j+jp\equiv a\pmod{s+1}.
\]

The binary VT covering property guarantees that the scan finds
such a pair $(j,p)$. Let $r$ be the least nonnegative residue of
$b-\sum_{i=1}^{s-1}\lfloor v_i/2\rfloor$ modulo $\lfloor q/2\rfloor$.
Insert $2r+p$ at position $j$ in $v$. This symbol has parity $p$
and contributes $r$ to the second checksum, so the resulting word
belongs to $\mathrm{VT}_{a,b}(s)$. Deleting the inserted symbol
recovers $v$. The procedure takes $\bigO(s)$ arithmetic operations.
The initial sums take $\bigO(s)$ operations, and each step of the scan
takes constant time since $T_{j+1}=T_j-z_j$ for $j<s$. From now on, whenever we mention the VT codes, it will be understood as the VT-code over a general alphabet.

\subsection{Construction}

We combine the single-deletion covering property of VT codes with
Lemma~\ref{lem:product} and Theorem~\ref{thm:transfer}. For fixed
$q\ge 2$ and $R\ge 1$ and all sufficiently large $n$, construct
$S_Q$ as follows.

\begin{enumerate}
    \item \emph{Choose the prefix length and the tail lengths.}
    Set $m=\lfloor n/(R+1)\rfloor$ and $k=n-m$. Write
    $k=s_1+\cdots+s_R$, where $s_1\le\cdots\le s_R$ and the
    lengths differ by at most one.

    \item \emph{Build the tail code.}
    For each $i$, choose a smallest VT class $C_i=\VT_{a,b}(s_i)$,
    breaking ties by the lexicographically least syndrome pair
    $(a,b)$. Set
    \[
    C=\{c_1\cdots c_R : c_i\in C_i \text{ for all } i\}.
    \]
    By Lemma~\ref{lem:product}, $C$ is a deletion covering code
    of radius $R$ and codeword length $k$. Since the $(s_i+1)\lfloor q/2\rfloor$ VT classes
partition $\Sigma^{s_i}$ and $C_i$ is a smallest
such class, we have
\[
    |C_i| \leq \frac{q^{s_i}}{(s_i+1)\lfloor q/2\rfloor}.
\]

    \item \emph{Form and concatenate the blocks.}
    Let $Q\subseteq\Sigma^m$ be a prefix set equipped with a total
    order. For each $u\in Q$ in this order and each $c\in C$ in
    lexicographic order, form the block $uc\,\pref_{n-1}(uc)$.
    Concatenate the blocks cyclically to obtain $S_Q$.
\end{enumerate}

By Theorem~\ref{thm:transfer}, $S_Q$ is a deletion covering
sequence of order $n$ and radius $R$. Each pair $(u,c)\in Q\times C$ contributes one block of length
$2n-1$. Combining with the bound on $|C_i|$, we can obtain
\[
|S_Q|=(2n-1)|Q|\prod_{i=1}^R|C_i|
\le
\frac{(2n-1)|Q|q^{n-m}}
     {\lfloor q/2\rfloor^R\prod_{i=1}^R(s_i+1)}.
\]
Since $m\sim n/(R+1)$ and $s_i\sim n/(R+1)$ for every $i$,
\begin{align}
    |S_Q|\le
\left(\frac{2(R+1)^{R+1}}{\lfloor q/2\rfloor^R}+o(1)\right)
\frac{m|Q|}{q^m}\frac{q^n}{n^R}.
\label{eq:length-bound}
\end{align}
We will now choose two specific prefix sets. 

\paragraph{The unavoidable set $U$.}
Let $U\subseteq\Sigma^m$ be the unavoidable set constructed
in~\cite[Theorem~2]{chp2004}. By Lemma~\ref{lem:prefixset},
$U$ is a prefix set and contains exactly one representative
of each necklace of length $m$. We order the elements of $U$ by their
lexicographically least rotations and use this order to form $S_U$.

\paragraph{The prenecklace set $P_m$.}
For each $L\ge m$, let $\mathcal{N}_L$ be the set of rotation
classes in $\Sigma^L$. For $A\in\mathcal{N}_L$, write
$\displaystyle\min_{\mathrm{lex}} A$ for its lexicographically least
representative. We define the set of length-$m$ \emph{prenecklaces} to be
\[
P_m=\bigcup_{L\ge m}
\bigl\{\pref_m(\min_{\mathrm{lex}} A): A\in\mathcal{N}_L\bigr\}.
\]

Every word of length $L\ge m$ has a rotation equal to the least
representative of its class, whose length-$m$ prefix lies in $P_m$.
Thus $P_m$ is a prefix set. We order it lexicographically and
write $S_P=S_{P_m}$. Prenecklaces can be described by Lyndon words, and this description makes them easy to count and to rank. A \emph{Lyndon word} is a nonempty word $z$ satisfying
$z< \rot_j(z)$ for every $1\le j<|z|$.
Let $\Lambda(d)$ be the number of
Lyndon words of length $d$ over $\Sigma$. By Witt's formula \cite{lothaire1997}
\[
\Lambda(d)=\frac{1}{d}\sum_{e\mid d}\mu(e)\,q^{d/e} \leq \dfrac{q^d}{d}
\]
where $\mu$ is the M\"obius function.
\begin{lemma}\label{lem:prenecklace}
The map $z\mapsto\pref_m(z^\infty)$ is a bijection from the Lyndon words of
length at most $m$ onto $P_m$; consequently
$|P_m|=\sum_{d=1}^m\Lambda(d)=(1+o(1))\,q^{m+1}/((q-1)m)$.
\end{lemma}

\begin{proof}
First, let $u\in P_m$ be the beginning of a least
rotation $y$. For $1\le j<m$, the first $m-j$ symbols of $\rot_j(y)$ are
$u_{j+1}\cdots u_m$, and $y\le\rot_j(y)$ implies
$u_1\cdots u_{m-j}\le u_{j+1}\cdots u_m$. Let $d$ be the least period of $u$,
allowing $d=m$, and let $z=u_1\cdots u_d$. For $1\le j<d$ the preceding
inequality is strict, since equality would make $j$ a period of $u$. As $u$ is
a prefix of $z^\infty$, the word $u_{j+1}\cdots u_m$ is a prefix of
$\rot_j(z)^\infty$, so the first mismatch gives $z^\infty<\rot_j(z)^\infty$;
both words have period $d$, which forces $z<\rot_j(z)$. Hence $z$ is a Lyndon
word and $u=\pref_m(z^\infty)$. 

Second, if $z$ is a Lyndon word of length
$d\le m$, then every rotation of $z^{\lceil m/d\rceil}$ is a power of a rotation
of $z$ and is not smaller than $z^{\lceil m/d\rceil}$, so
$\pref_m(z^\infty)\in P_m$. 

Third, Lyndon words of the same length $d$ differ
in the first $d$ symbols of their images. If Lyndon words $z$ and $z'$ with
$|z|<|z'|\le m$ had the same image, then $z'$ would be a prefix of a word with
period $|z|$, so $z'$ would have a proper border, which is impossible for a
Lyndon word~\cite{lothaire1997}.

The asymptotic count follows by splitting the sum. The Möbius formula
$\Lambda(d)=\frac1d\sum_{e\mid d}\mu(e)q^{d/e}$ gives
$\Lambda(d)=q^d/d+\bigO(q^{d/2})$, and these error terms sum to
$\bigO(q^{m/2})=o(q^m/m)$. Moreover,
$\frac{m}{q^m}\sum_{d=1}^m\frac{q^d}{d}=\sum_{j=0}^{m-1}q^{-j}\frac{m}{m-j}\to
\frac{q}{q-1}$, because $m/(m-j)\to1$ for each fixed $j$ and the terms with
$j>m/2$ contribute at most $2m\sum_{j>m/2}q^{-j}=o(1)$.
\end{proof}

The necklace asymptotic gives $|U|=N(m)\sim q^m/m$, while
Lemma~\ref{lem:prenecklace} gives
\[
|P_m|=\sum_{d=1}^m\Lambda(d)
\sim \frac{q}{q-1}\frac{q^m}{m}.
\]
Combining these inequalities with the bound \eqref{eq:length-bound}, we can obtain
\[
|S_U|\le
\left(\frac{2(R+1)^{R+1}}{\lfloor q/2\rfloor^R}+o(1)\right)
\frac{q^n}{n^R},
\qquad
|S_P|\le
\left(\frac{q}{q-1}\frac{2(R+1)^{R+1}}{\lfloor q/2\rfloor^R}
+o(1)\right)\frac{q^n}{n^R}.
\]

\subsection{Efficient addressing}
We will first give two algorithms for accessing $S_P$ without generating the
entire sequence. Given a target $y\in\Sigma^{n-R}$, the first
algorithm finds the address of a length-$n$ window of $S_P$ that
contains $y$ as a subsequence. Given an address, the second
algorithm returns the length-$n$ window starting there.

The \emph{address} of a window is its zero-based starting position
in $S_P$. Thus the valid addresses are $0,\ldots,|S_P|-1$, and
windows are read cyclically.

\paragraph{Locating a block.}
Let $u\in P_m$ and let $c=c_1\cdots c_R\in C$, where
$c_i\in C_i$ for each $i$. The blocks of $S_P$ are ordered
lexicographically by $u$ and, within each prefix group, by $c$.
For arbitrary words $u \in \Sigma^m$ and
$c_i \in \Sigma^{s_i}$, define
\[
 p(u) = \bigl|\{v \in P_m : v < u\}\bigr|,
 \qquad
 p_i(c_i) = \bigl|\{d \in C_i : d < c_i\}\bigr|.
\]
When $u \in P_m$ and $c_i \in C_i$, these quantities
are their respective zero-based lexicographic ranks. Let $\beta(u,c)$ denote the zero-based index of $B(u,c)$, that is,
the number of blocks preceding it.

Each of the $p(u)$ earlier prefixes contributes $|C|$ blocks.
Within the group for $u$, consider an earlier tail whose first
differing piece is at position $i$. Its first $i-1$ pieces agree
with those of $c$, its $i$-th piece has $p_i(c_i)$ smaller choices,
and each later piece can be chosen freely. Summing over the first
differing piece gives
\[
\beta(u,c)
=
p(u)|C|+\sum_{i=1}^{R}p_i(c_i)\prod_{j=i+1}^{R}|C_j|,
\]

where the empty product is $1$. Since each block has length
$2n-1$, the first symbol of $B(u,c)$ has zero-based address
$(2n-1)\beta(u,c)$. Thus locating the block reduces to computing
$p(u)$ and the ranks $p_i(c_i)$.

\paragraph{Computing the prefix rank $p(u)$.}
By Lemma~\ref{lem:prenecklace}, every element of $P_m$ is
$\pref_m(z^\infty)$ for a unique Lyndon word $z$ of length at
most $m$. For each $1\le d\le m$, put $w_d=\pref_d(u)$ and let
$L_{<}(w_d)$ count the Lyndon words of length $d$ that are
strictly smaller than $w_d$. If $|z|=d$ and $z\ne w_d$, then
the comparison between $\pref_m(z^\infty)$ and $u$ is decided
within their first $d$ symbols. For $z=w_d$, we compare the full
length-$m$ words. Thus
\[
p(u)=\sum_{d=1}^{m}
\left(
L_{<}(w_d)
+\mathbf{1}\bigl\{w_d\text{ is Lyndon and }\pref_m(w_d^\infty)<u\bigr\}
\right).
\]

The algorithm of Kociumaka, Radoszewski, and Rytter~\cite{krr2016}
computes the number $L_{\leq}(w_d)$ of Lyndon words of
length $d$ that are lexicographically at most $w_d$
in polynomial time. Hence,
\[
 L_{<}(w_d)
 = L_{\leq}(w_d)
 - \mathbf{1}\{w_d \text{ is Lyndon}\}.
\]
\paragraph{Computing the tail ranks $p_i(c_i)$.}
Fix $i$, write $c_i=x_1\cdots x_s$, and let $(a,b)$ be the
syndrome pair defining $C_i$. Set $h=\lfloor q/2\rfloor$.
For $0\le t\le s$, let $F_t(r_1,r_2)$ count the words in
positions $t+1,\ldots,s$ that contribute residues $(r_1,r_2)$
to the two VT checksums. All residue arguments are taken modulo
$s+1$ and $h$, respectively. The empty suffix gives
$F_s(r_1,r_2)=\mathbf{1}\{(r_1,r_2)=(0,0)\}$. Filling the table
backward, we obtain
\[
F_{t-1}(r_1,r_2)
=
\sum_{\sigma\in\Sigma}
F_t\left(
r_1-t(\sigma\bmod 2),\,
r_2-\left\lfloor\frac{\sigma}{2}\right\rfloor
\right),
\qquad t=s,\ldots,1.
\]
In particular, $|C_i|=F_0(a,b)$.

To compute $p_i(c_i)$, group the earlier codewords by their
first differing position $t$ and the smaller symbol
$\sigma<x_t$ at that position. Let $A_{t,\sigma}$ and
$B_{t,\sigma}$ be the checksum contributions of the fixed
prefix $x_1\cdots x_{t-1}\sigma$. The remaining suffix must
supply residues $a-A_{t,\sigma}$ and $b-B_{t,\sigma}$, so
\[
p_i(c_i)
=
\sum_{t=1}^{s}\ \sum_{\substack{\sigma\in\Sigma\\ \sigma<x_t}}
F_t\bigl(a-A_{t,\sigma},\,b-B_{t,\sigma}\bigr).
\]

Each earlier codeword is counted once, at its first differing
position. The table takes $\bigO(s(s+1)hq)$ additions to fill, and
a rank query takes $\bigO(sq)$ table lookups.

\paragraph{Encoding a target.}
Given a target $y\in\Sigma^{n-R}$, compute its lexicographically
least rotation $y'$ and record a shift $j\in\{0,\ldots,n-R-1\}$
such that $y=\rot_j(y')$. Write $y'=uv$, where $u=\pref_m(y')$.
By the definition of $P_m$, we have $u\in P_m$.

Split $v$ into consecutive pieces $v_1,\ldots,v_R$ of lengths
$s_1-1,\ldots,s_R-1$. Apply the VT covering procedure to each
$v_i$ to obtain $c_i\in C_i$ by inserting one symbol. Set
$c=c_1\cdots c_R$ and $x=uc$. Mark the positions in $x$ that
come from $y'$, leaving the $R$ inserted symbols unmarked.
If the marked positions are $e_1<\cdots<e_{n-R}$, set $t = 0$ if $j = 0$, otherwise set $t = e_j$.

\begin{figure}[htbp]
\centering
\begin{tikzpicture}[x=5mm, y=7mm, font=\small]
    \fill[gray!10] (0,2.2) rectangle (10,3);
    \draw (0,2.2) rectangle (10,3);
    \foreach \k in {1,...,9}
        \draw[gray!55] (\k,2.2) -- (\k,3);
    \node[left] at (0,2.6) {$y'$};

    \fill[gray!10] (0,0) rectangle (14,.8);
    \foreach \k in {3,7,10,13}
        \fill[blue!25] ({\k-1},0) rectangle (\k,.8);
    \draw (0,0) rectangle (14,.8);
    \foreach \k in {1,...,13}
        \draw[gray!55] (\k,0) -- (\k,.8);
    \node[left] at (0,.4) {$x$};

    \foreach \source/\target in
        {1/1,2/2,3/4,4/5,5/6,6/8,7/9,8/11,9/12,10/14}
        \draw[->,gray!80]
            ({\source-.5},2.16) -- ({\target-.5},.86);

    \node at (5.5,2.6) {$y'_j$};
    \node at (7.5,.4) {$y'_j$};

    \draw[red!75!black,thick] (6,2.08) -- (6,3.12);
    \draw[red!75!black,thick] (8,-.12) -- (8,.94);
    \draw[<->,red!75!black] (0,3.25) --
        node[above] {$j$ symbols} (6,3.25);
    \draw[<->,red!75!black] (0,-.32) --
        node[below] {$t=e_j$ positions} (8,-.32);
\end{tikzpicture}
\caption{The arrows track the symbols of $y'$ in $x$, and the blue
cells are the inserted symbols. The first $t$ positions of $x$
contain exactly the first $j$ symbols of $y'$.}
\label{fig:encoding-cut}
\end{figure}
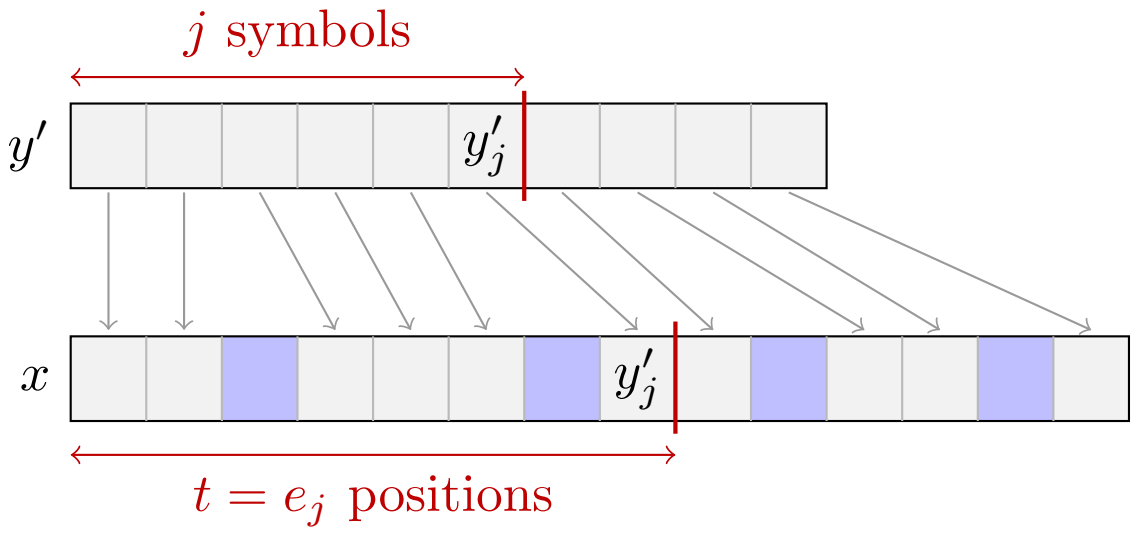

As shown in Figure \ref{fig:encoding-cut}, cutting $x$ after its first $t$ symbols moves exactly the first
$j$ marked symbols to the end. Thus the marked symbols in
$\rot_t(x)$ spell $\rot_j(y')=y$, so $\rot_t(x)$ covers $y$. The window $\rot_t(x)$ occurs at offset $t$ in $B(u,c)$. Since the block has index $\beta(u,c)$ and every block has
length $2n-1$, the encoder returns the zero-based address $(2n-1)\beta(u,c)+t.$

\paragraph{Decoding an address.}
Given a zero-based address $a\in\{0,\ldots,|S_P|-1\}$, write
\[
a=(2n-1)b+t,\qquad 0\le t<2n-1.
\]

Then $b$ is the index of the block containing the starting
position, and $t$ is the offset within that block. To recover the pair $(u,c)$ for block $b$, divide $b$ by $|C|$.
The quotient is $p(u)$, and the remainder is the rank $r$ of
$c$ within $C$. For $i=R,R-1,\ldots,1$, take $p_i(c_i)$ to be
the remainder upon dividing $r$ by $|C_i|$, then replace $r$
by the quotient. This reverses the block-index formula.

Recover $u$ and each $c_i$ from their ranks by binary search.
For $S=P_m$ or $S=C_i$, the word with zero-based rank $r$ is
the lexicographically least word $w$ of the appropriate length
for which at least $r+1$ elements of $S$ are at most $w$.
This count is monotone in $w$ and is obtained from the ranking
formula by adding $1$ when $w\in S$. We thus recover the center
$x=uc_1\cdots c_R$ and its block $B_b$.

\begin{figure}[htbp]
\centering
\begin{tikzpicture}[x=2.6mm, y=7mm, font=\small]
    \fill[gray!8] (0,0) rectangle (30,1);
    \fill[blue!20] (11,0) rectangle (19,1);
    \draw (0,0) rectangle (30,1);

    \draw[red!75!black,thick] (11,-.15) -- (11,1.15);
    \draw[double, double distance=1pt] (15,0) -- (15,1);
    \draw (19,0) -- (19,1);

    \node at (5.5,.5)  {$\cdots$};
    \node at (13,.5)   {$z$};
    \node at (17,.5)   {$z'$};
    \node at (24.5,.5) {$\cdots$};

    \draw[decorate,decoration={brace,amplitude=4pt}]
        (0,1.25) -- node[above=5pt] {$B_b$} (15,1.25);
    \draw[decorate,decoration={brace,amplitude=4pt}]
        (15,1.25) -- node[above=5pt] {$B_{b^+}$} (30,1.25);

    \draw[blue!70!black,decorate,
          decoration={brace,mirror,amplitude=4pt}]
        (11,-.25) -- node[below=5pt] {Length-$n$ window $zz'$}
        (19,-.25);
\end{tikzpicture}
\caption{The red line marks the starting offset $t$. The blue
window reads the last $k=2n-1-t$ symbols of $B_b$, followed by
the first $n-k$ symbols of the next block $B_{b^+}$.}
\label{fig:decoding-crossing-window}
\end{figure}
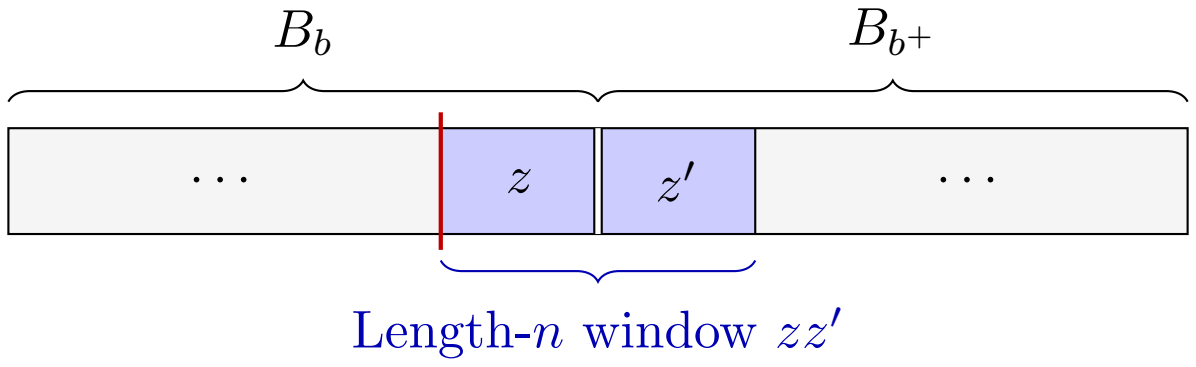

If $t\le n-1$, the window lies entirely in $B_b$ and equals
$\rot_t(x)$. Otherwise, let $k=2n-1-t$ and let $b^+$ be the
index of the next block in cyclic order. The window consists of
the $k$-symbol suffix $z$ of $B_b$ followed by the
$(n-k)$-symbol prefix $z'$ of $B_{b^+}$ as illustrated in Figure \ref{fig:decoding-crossing-window}.


 In this case, reconstruct $B_{b^+}$
by the same procedure and return $zz'$. The decoder therefore
reconstructs at most two blocks. We will now show that this procedure can also be extended for accessing $S_U$.

\begin{remark}[Efficient addressing for $S_U$]
Let $\mathcal{R}_m$ be the set of lexicographically least
representatives of the length-$m$ necklaces. We have $|\mathcal{R}_m| = N(m)$. The \emph{main division}
of $w\in \mathcal{R}_m$ is the factorization $w=\lambda^a r$ in which
$\lambda$ is the shortest Lyndon prefix satisfying $a\geq 1$ and
$|r|<|\lambda|$. The construction of Champarnaud, Hansel, and Perrin
selects $u(w)=r\lambda^a$ from the necklace of $w$
\cite[Theorem~2]{chp2004}.

We order the prefixes $u(w)$ by the lexicographic order of $w$.
To rank $u\in U$, compute its least rotation $w$ and rank $w$ in
$\mathcal{R}_m$. To unrank a prefix, recover the representative $w$
at the given rank and compute $u(w)$. Necklace ranking and unranking
take $\bigO(m^2)$ and $\bigO(m^3\log q)$ time, respectively, on a unit-cost
RAM~\cite[Theorems~1 and~2]{sawada2017}. The main division takes
$\bigO(m^2)$ time by testing the candidate prefixes in increasing order
of length, using a linear-time Lyndon test and a scan of $w$ for each
candidate.

The encoder scans the length-$m$ prefixes of the target's rotations.
A candidate $v$ belongs to $U$ exactly when $v=u(w)$ for its least
rotation $w$. The tail-code operations, block-index calculation, and
window extraction proceed as for $S_P$.
\end{remark}

\begin{remark}[Running time of the addressing algorithms]
For both $S_P$ and $S_U$, encoding and decoding take time polynomial
in $n$ and $q$. Prefix
ranking and unranking are polynomial-time operations in both cases.
The VT suffix-counting tables can also be built in polynomial time
and used to rank and unrank the tail components. The decoder
reconstructs at most two consecutive blocks to read a window.
All counts, ranks, and addresses have $\bigO(n\log q)$ bits, so the
required integer arithmetic takes polynomial time as well.
\end{remark}

\section{Conclusion and Future Work}\label{sec:conclusion}

In this paper, we have studied covering sequences for insertions and deletions. For every fixed alphabet size $q\ge2$ and radius $R\ge1$, we have shown that the minimum length of such a sequence has order $q^n/n^R$ for both insertions and deletions, which matches the order of the minimum size of an ordinary covering code. Moreover, for deletions, we have given two explicit constructions that support polynomial-time addressing.

The main open problem is to determine the leading constants. Even for a single deletion over the binary alphabet, a gap remains. In this case, the weighted lower bound and the upper bound from Varshamov--Tenengolts codes give $A_\D=1$ for ordinary covering codes~\cite{lenz2021}, and hence Corollary~\ref{cor:constant} yields $1\le B_\D\le8$. The factor $8$ comes from two steps of the transfer construction. First, writing all rotations of a center of length $n$ in a block of length $2n-1$ costs an asymptotic factor of $2$. Second, splitting the center into a prefix and a tail costs a factor of $1/(\alpha(1-\alpha))$, which is minimized at $\alpha=1/2$, where it equals $4$. Therefore, one way to improve the upper bound is to let consecutive blocks overlap while keeping the windows needed for coverage. In addition, since the transfer bound of Theorem~\ref{thm:transfer} holds for every finite $n$ and $q$, it can also be used to study covering sequences in the large-alphabet regime considered in~\cite{xie2026}.

For insertions, an algorithmic question remains open. Our proof of Theorem~\ref{thm:order} relies on the existence of radius-one insertion covering codes~\cite{lenz2021}, which are not explicit. It would therefore be interesting to construct an order-optimal insertion covering sequence in which a window covering a given word can be found, and the window at a given address can be read, in polynomial time.

Finally, our addressing algorithms suggest a possible connection to post-quantum cryptography. Lattice-based homomorphic encryption~\cite{gentry2009} allows computation on encrypted data, and its security rests on lattice problems that are believed to be hard even for quantum computers~\cite{regev2009}. This makes it a natural tool for private approximate sequence matching in the post-quantum setting. In our deletion construction, a client could encrypt the address of a window that covers its source word, and a server could then evaluate the window decoder homomorphically and compare the encrypted window with a query. Since the source word is a subsequence of the window, the two words are at insertion--deletion distance $R$. Hence, by the triangle inequality, the distance from the window to the query differs from the distance from the source word to the query by at most $R$. However, it remains open whether this approach offers a better trade-off between communication and computation than encrypting the source word directly or encrypting the index of a codeword in an ordinary covering code.

\section*{Acknowledgment}
The work was funded by the Ministry of Education and Training of Vietnam under project code CT2025.EA.BKA.08

\section*{AI Use Disclosure}

The research ideas are by the authors. ChatGPT (OpenAI) was used to help work out and check the details of the proofs. The authors verified the correctness and originality of all content, including references.

\bibliographystyle{unsrt}
\bibliography{references}
\end{document}